\documentclass{fundam}

\publyear{26}
\papernumber{2102}
\volume{185}
\issue{1}

\usepackage{url} 
\usepackage{tikz}
\usepackage{amsmath}
\usepackage{amsfonts}
\usepackage{amssymb}

\newcommand{\ecc}{\operatorname{ecc}}
\newcommand{\diam}{\operatorname{diam}}
\newcommand{\DEI}{\operatorname{DEI}}
\newcommand{\ICE}{\xi_{ce}^{-1}}
\newcommand{\cT}{\mathcal T}
\newcommand{\cD}{\mathcal D}
\newcommand{\cI}{\mathcal I}
\newcommand{\eps}{\varepsilon}
\DeclareMathOperator*{\argmin}{arg\,min}

\begin{document}

\title{Extremal Trees for Degree-Eccentricity Indices}

\address{darja.rupnik-poklukar@fs.uni-lj.si}

\author{Darja Rupnik Poklukar\\
Faculty of Mechanical Engineering \\
University of Ljubljana \\ A\v{s}ker\v{c}eva 6, 1000 Ljubljana, Slovenia\\
darja.rupnik-poklukar{@}fs.uni-lj.si
 }

\maketitle

\runninghead{D. Rupnik Poklukar}{Extremal Trees for Degree-Eccentricity Indices}

\begin{abstract}
We study the maximum of the general degree-eccentricity index over trees of prescribed order and exact maximum degree, with a negative degree exponent and an eccentricity exponent of at least one. We first prove that every maximizer is a caterpillar. Strict convexity and an exchange argument then determine, for each feasible diameter, a unique maximizing caterpillar up to isomorphism. Consequently, the global problem reduces to comparing a finite family of canonical trees. For the inverse
connective eccentricity index, we derive explicit candidate values and show that the broom is uniquely optimal among trees of largest possible diameter. An explicit family demonstrates that the broom need not be a global maximizer. For maximum degree three, we characterize all maximizing diameters using at most four candidates and derive asymptotic formulas for the optimal diameter and maximum value.
\end{abstract}




\section{Introduction}
\label{sec:introduction}

Vertex degrees and eccentricities measure different aspects of a graph, the degree describes a vertex's immediate neighborhood, whereas its eccentricity records the greatest distance from that vertex. The general degree-eccentricity index combines these quantities through two real parameters,
\[
\DEI_{a,b}(G)=\sum_{v\in V(G)}d_G(v)^a\ecc_G(v)^b.
\]
This family includes the eccentric connectivity index at $(a,b)=(1,1)$, the connective eccentricity index at $(1,-1)$, and the total eccentricity index at $(0,1)$. Varying the parameters changes the relative contributions of high degrees and large  distances, and can change the structure of the extremal graphs.

For the classical eccentric connectivity index, Ili\'c and Gutman
\cite{IlicGutman2011} proved that the broom is the  unique maximizer among trees of prescribed order and maximum degree. Vetr\'ik and Masre \cite{VetrikMasre2020} introduced the general eccentric connectivity index, which is the subfamily $\DEI_{a,1}$, and obtained sharp bounds for trees under order, diameter, or pendant-vertex constraints, as well as bounds for unicyclic graphs. These results illustrate the importance of
structural constraints in eccentricity-based extremal problems.

Masre and Vetr\'ik \cite{MasreVetrik2021Graph} introduced the two-parameter index and established bounds for connected graphs subject to several graph invariants. In particular, they obtained lower bounds in the range $a<0$, $b>0$ under constraints involving independence number, vertex cover number, or minimum degree. Their subsequent work on trees
\cite{MasreVetrik2021Trees} treated the prescribed matching number,
independence number, domination number, and bipartition in parameter ranges with positive $a$. Masre \cite{Masre2023Diameter} also studied trees with prescribed diameter or number of pendant vertices, obtaining sharp bounds in ranges with $a>0$.

The closest setting to the present work is that of Casselgren and Masre \cite{CasselgrenMasre2024}, who determined sharp bounds for trees of prescribed order and maximum degree when $a\ge1$, $b\le0$ and when $0\le a\le1$, $b\ge0$. In the latter range, the broom attains the upper bound. Their Problem~3.1 asks for upper and lower bounds when $a<0$ and $b>0$. More recently, Casselgren and Masre \cite{CasselgrenMasre2025Unicyclic} considered the general index on unicyclic graphs of prescribed order, girth, and maximum degree in the ranges $a\ge1$, $b\le0$ and $0\le a\le1$, $b\ge0$.

Here we address the maximum part of Problem~3.1 for $a<0$ and $b\ge1$.
In this range, the degree factor is decreasing and strictly convex,
whereas the eccentricity factor is increasing. We first use a leaf
transfer that preserves the degree multiset to show that every maximizer is a caterpillar. In fact, this reduction holds for all real $a$ when $b\ge1$. Once a diameter is fixed, the eccentricities of the internal path vertices are fixed as well. Strict convexity concentrates the additional leaves, and an exchange argument places larger groups at the vertices of larger eccentricity. These two steps identify one canonical caterpillar, up to isomorphism, for each feasible diameter. They yield a finite formula for the global maximum and characterize all maximizing trees. For general $a,b$ and $\Delta$, the optimal diameter remains to be selected from the feasible set.

We then specialize to the inverse connective eccentricity index
\[
\ICE(G)=\DEI_{-1,1}(G)
=\sum_{v\in V(G)}\frac{\ecc_G(v)}{d_G(v)},
\]
which has also been studied in relation to graph operations
\cite{PattabiramanSuganya2021}. We derive an explicit expression for the canonical candidates and show that the broom is uniquely optimal among trees of the largest possible diameter. Its global optimality, however, fails already at order $34$ and maximum degree $3$. In this degree-three case, the candidate value is a concave quadratic on each parity class of the diameter. This determines all maximizing diameters and gives $D=15n/16+\mathcal{O}(1)$, together with an asymptotic formula for the maximum.

The paper is organized as follows. 
Section~\ref{sec:preliminaries}
introduces the notation and establishes two facts about diametral paths.
Section~\ref{sec:caterpillar-reduction} proves the caterpillar reduction.
Section~\ref{sec:leaf-allocation} determines the optimal leaf allocation at a fixed diameter and gives the global characterization.
Section~\ref{sec:inverse-index} derives explicit formulas for $\ICE$ and examines the role of the broom. Section~\ref{sec:degree-three} completes the diameter optimization for maximum degree three. 
Finally, Section~\ref{sec:conclusions} summarizes the results and discusses remaining questions.

\section{Preliminaries}
\label{sec:preliminaries}

All graphs in this work are finite, simple, and connected, and have at least two vertices. For a vertex $v$, write $d_G(v)$ for its degree and
\[
\ecc_G(v)=\max_{w\in V(G)}d_G(v,w)
\]
for its eccentricity. The graph distance $d_G(v,w)$ is distinguished from the degree by its two arguments. We write $\Delta(G)$ for the maximum degree and $\diam(G)$ for the
maximum eccentricity. The order of $G$ is $|V(G)|$. A vertex of degree one is called a leaf or a pendant vertex. A path $P_m$ has $m$ vertices and length $m-1$. A path is called diametral if its length equals the diameter of the graph.

For $n\ge3$ and $2\le\Delta\le n-1$, put
\[
\cT_{n,\Delta}=\big\{T:T\text{ is a tree of order }n,\ \Delta(T)=\Delta\big\}.
\]
For real $a,b$, \emph{the degree-eccentricity index} with parameters $a$ and $b$ is defined by
\[
\DEI_{a,b}(G)=\sum_{v\in V(G)}d_G(v)^a\ecc_G(v)^b.
\]
A tree of order at least three is a caterpillar if its non-pendant vertices induce a path (possibly a single vertex). The broom $B_{n,\Delta}$ is formed from a path on $n-\Delta+1$ vertices by attaching $\Delta-1$ leaves to one endpoint.
For $\Delta\ge3$ it has exactly one vertex of degree $\Delta$; for
$\Delta=2$ it is a path $P_n$.

Let $P$ be a path in a tree $T$. For $v\in V(T)$, \emph{the
attachment vertex of $v$ on $P$} is the unique vertex $u\in V(P)$ such that, for every $x\in V(P)$, the unique path from $v$ to $x$ first meets $P$ at $u$.
If $v\in V(P)$, its attachment vertex is $v$ itself.
Uniqueness follows from the absence of cycles in a tree.

\begin{lemma}
\label{lem:endpoints}
Let $P=u_0u_1\cdots u_D$ be any diametral path of a tree $T$. For every $v\in V(T)$,
\[
\ecc_T(v)=\max\{d_T(v,u_0),d_T(v,u_D)\}.
\]
More precisely, let $u_j$ be the attachment vertex of $v$ on $P$, and put $h=d_T(v,u_j)$. Then
\[
\ecc_T(v)=h+\max\{j,D-j\}.
\]
\end{lemma}
\begin{proof}
Let $w\in V(T)$ be arbitrary, let $u_i$ be its attachment vertex on $P$, and put $t=d_T(w,u_i)$. Since $P$ is diametral, its length $D$ equals $\diam(T)$. Hence
\[
t+i=d_T(w,u_0)\le D,
\qquad
t+D-i=d_T(w,u_D)\le D,
\]
and therefore $t\le\min\{i,D-i\}$.
The walk through $u_j$ and $u_i$ gives
\[
d_T(v,w)\le h+|j-i|+t\le h+\max\{j,D-j\}.
\]
Indeed, for $i\le j$ use $t\le i$, and for $i\ge j$ use $t\le D-i$.
One of $u_0,u_D$ attains the resulting upper bound.
\end{proof}

The next lemma bounds the diameter in $\cT_{n,\Delta}$ and characterizes the trees attaining this bound.

\begin{lemma}
\label{lem:max-diameter-structure}
If $T\in\cT_{n,\Delta}$, then $\diam(T)\le n-\Delta+1$.
For $\Delta\ge3$, equality holds if and only if $T$ is obtained from a path $u_0\cdots u_D$, where $D=n-\Delta+1$, by attaching $\Delta-2$ leaves to a single internal vertex $u_j$.
\end{lemma}

\begin{proof}
For $\Delta=2$ the assertion follows from $T=P_n$. For $\Delta\ge 3$, take a diametral path $P$ of length $D$ and a vertex $v$ of degree $\Delta$. 
If $v$ belongs to $P$, it is internal and has $\Delta-2$ neighbors outside $P$, giving $n\ge D+1+\Delta-2$. 
If $v$ does not belong to $P$, it and at least $\Delta-1$ neighbors in branches away from $P$ lie outside $P$, giving the stronger bound $n\ge D+1+\Delta$.

Suppose now that $\Delta\ge3$ and $D=n-\Delta+1$. The second case is impossible. There are exactly $\Delta-2$ vertices outside $P$, and these must be precisely the neighbors of $v$ outside $P$. They are all leaves.
Conversely, attaching these leaves to any internal vertex preserves the length $D$ of a longest path and gives maximum degree $\Delta$.
\end{proof}


\section{Every maximizer is a caterpillar}
\label{sec:caterpillar-reduction}

Our first step is to reduce the maximization problem over $\cT_{n,\Delta}$ to caterpillars when $b\ge1$. We show that a tree with a non-pendant vertex outside a diametral path admits a transformation that preserves its order and maximum degree while strictly increasing $\DEI_{a,b}$. Consequently, every maximizer is a caterpillar. This structural reduction will allow us to optimize the placement of leaves along a diametral path in the next section.

\begin{lemma}
\label{lem:maximizer-caterpillar}
Let $a\in\mathbb{R}$ and $b\ge1$, and suppose that $T$
maximizes $\DEI_{a,b}$ over $\cT_{n,\Delta}$.
Every vertex outside any diametral path of $T$ is pendant. In particular, $T$ is a caterpillar.
\end{lemma}

\begin{proof}
Let $P=u_0\cdots u_D$ be any diametral path of $T$, and suppose that a
non-pendant vertex lies outside $P$. Choose such a vertex $x$ at maximum
distance from $P$. It has exactly one neighbor on the path from $x$ to
$P$. Every other neighbor is farther from $P$ and hence is pendant by
the choice of $x$. Denote these pendant neighbors by $y_1,\ldots,y_s$;
since $x$ is non-pendant, $s\ge1$.
Put $e=\ecc_T(x)$. Then
$
d_T(x)=s+1$ and $ \ecc_T(y_i)=e+1\le D,
$
from Lemma~\ref{lem:endpoints}, since their paths to both endpoints pass
through $x$.

\medskip

Form $T'$ by replacing each $xy_i$ with $u_0y_i$, for $1\le i\le s$.
The transferred vertices remain leaves, so $T'$ is again a tree of order $n$.
The endpoint $u_0$ has degree one in $T$. Thus the degrees of $x$ and $u_0$ are exchanged and all other degrees are unchanged. In particular, $T'\in\cT_{n,\Delta}$.

Distances between vertices other than $y_1,\ldots,y_s$ are unchanged.  Hence, for every such vertex $z$,
\[
\begin{aligned}
\ecc_{T'}(z)
&\ge \max\{d_{T'}(z,u_0),d_{T'}(z,u_D)\}\\
&= \max\{d_T(z,u_0),d_T(z,u_D)\}
 = \ecc_T(z),
\end{aligned}
\]
where the last equality follows from Lemma~\ref{lem:endpoints}
applied to $T$.
Moreover,
\[
\ecc_{T'}(u_0)=D,\quad \ecc_{T'}(x)\ge e,\quad
\ecc_{T'}(y_i)=D+1.
\]
The last equality is satisfied because every unchanged vertex is at a distance of at most $D$ from $u_0$, with an equality of $u_D$, and the other moved leaves are at a distance of two from $y_i$.

Comparing the contributions of $x,u_0,y_1,\ldots,y_s$ and using
the nondecrease for all other contributions gives
\begin{align}
\DEI_{a,b}(T')-\DEI_{a,b}(T)
&\ge (s+1)^aD^b+e^b+s(D+1)^b
       -D^b-(s+1)^ae^b-s(e+1)^b\notag\\
&=s\big((D+1)^b-(e+1)^b\big)
 -\big(1-(s+1)^a\big)(D^b-e^b).\label{eq:pendant-difference}
\end{align}
Since $b\ge1$, the function $t\mapsto(t+1)^b-t^b$ is not decreasing.
Consequently,
\[
(D+1)^b-(e+1)^b\ge D^b-e^b.
\]
Since $e+1\le D$, we have $D>e$ and hence $D^b-e^b>0$.
Moreover, $s-1+(s+1)^a>0$ because $s\ge1$.
The right-hand side of \eqref{eq:pendant-difference} is therefore at least
\[
\big(s-1+(s+1)^a\big)(D^b-e^b)>0.
\]
This contradicts maximality.

\end{proof}

\begin{remark}
The structural reduction holds for every real $a$. 
For $(a,b)=(-1,1)$ the lower bound in the proof simplifies to
$s^2(D-e)/(s+1)$. The same proof does not cover $0<b<1$, where the
increment comparison used above is reversed.
\end{remark}


\section{Optimal leaf allocation and the global maximum}
\label{sec:leaf-allocation}

The preceding section shows that every maximizer is a caterpillar when
$b\ge1$. For $a<0$, we now determine how its additional leaves must be distributed along a diametral path. We first fix the diameter and prove that the maximizing caterpillar is unique up to isomorphism. The global maximum is then obtained by comparing these optimal caterpillars over all feasible diameters.

\subsection{Caterpillars of fixed diameter}

Assume throughout this section that $n\ge4$ and $3\le\Delta\le n-1$,
and put $c=\Delta-2$.
Let $T\in\cT_{n,\Delta}$ be a caterpillar of diameter $D$, and let $P=u_0\cdots u_D$ be a diametral path of $T$.
For $1\le i\le D-1$, let $k_i$ denote the number of leaves outside $P$ that are adjacent to $u_i$.
For order $n$ and exact maximum degree $\Delta$, the constraints are
\begin{equation}
\label{eq:allocation-constraints}
k_i\in\{0,1,\ldots,c\},\qquad \max_i k_i=c,\qquad
\sum_{i=1}^{D-1}k_i=K:=n-D-1.
\end{equation}
Conversely, any integer vector satisfying these constraints defines such a caterpillar. An added leaf at $u_i$ is at distance at most $D$ from every path vertex, and two added leaves are at distance at most $D$. Hence the original path remains diametral. Put $e_i=\max\{i,D-i\}$. By Lemma~\ref{lem:endpoints},
the vertex $u_i$ has eccentricity $e_i$, while each additional leaf attached to it has eccentricity $e_i+1$.
The degree of $u_i$ is $k_i+2$, and the two endpoints of the diametral path have degree one and eccentricity $D$. Consequently,
\begin{equation}
\label{eq:caterpillar-value}
\DEI_{a,b}(T)=2D^b+\sum_{i=1}^{D-1}
\left((k_i+2)^a e_i^b+k_i(e_i+1)^b\right).
\end{equation}

We next define a candidate for the maximizing caterpillar at each feasible diameter. The construction places additional leaves at internal vertices of greatest eccentricity, filling each vertex to the degree bound before proceeding to the next. The results below will show that this allocation is optimal.
\begin{definition}
\label{def:canonical}
Let
\begin{equation}
\label{eq:diameter-set}
\cD_{n,\Delta}=
\left\{D\in\mathbb Z:
\left\lceil\frac{n+\Delta-3}{\Delta-1}\right\rceil
\le D\le n-\Delta+1\right\}.
\end{equation}
For $D\in\cD_{n,\Delta}$, start with $u_0\cdots u_D$ and order the
internal vertices by decreasing $e_i$, using smaller indices to break ties.
Thus the order is $u_1,u_{D-1},u_2,u_{D-2},\ldots$, with each internal vertex listed once. Attach the $K=n-D-1$ additional leaves in that order, giving each vertex $c$ leaves before proceeding to the next, except for a possible final incomplete group. We call the resulting tree the \emph{canonical caterpillar}
and denote it by $C_{n,\Delta,D}$.
\end{definition}

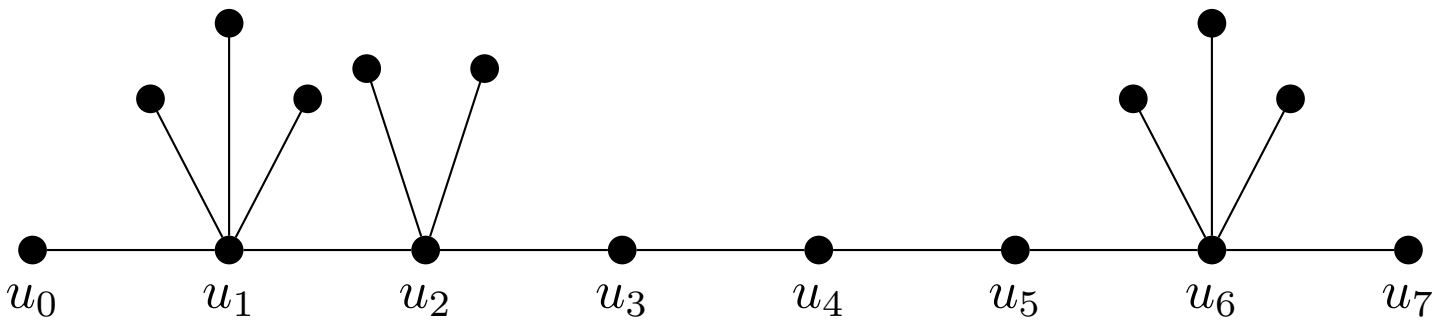
\begin{figure}[htbp]
\centering
\begin{tikzpicture}[
    x=1.3cm,
    y=1cm,
    vertex/.style={
        circle,
        draw,
        fill=black,
        inner sep=0pt,
        minimum size=5pt
    },
    every label/.style={font=\small}
]
\foreach \i in {0,...,7}{
    \node[vertex, label=below:{$u_{\i}$}]
        (u\i) at (\i,0) {};
}
\foreach \i [evaluate=\i as \j using int(\i+1)]
    in {0,...,6}{
    \draw (u\i)--(u\j);
}

\foreach \i in {1,6}{
    \foreach \dx/\dy in {-0.4/1.0,0/1.5,0.4/1.0}{
        \draw (u\i)--++(\dx,\dy) node[vertex] {};
    }
}

\foreach \dx in {-0.3,0.3}{
    \draw (u2)--++(\dx,1.2) node[vertex] {};
}
\end{tikzpicture}
\caption{The canonical caterpillar $C_{16,5,7}$, with diametral path $u_0u_1\cdots u_7$.
The full attachment groups occur at $u_1$ and $u_6$, and the remaining two leaves are attached at $u_2$.}
\label{fig:canonical-example}
\end{figure}

For example, let $n=16$, $\Delta=5$, and $D=7$.
Then $c=3$ and $K=n-D-1=8=2c+2$.
The construction first attaches three leaves to each of $u_1$ and $u_6$, and then two leaves to $u_2$.
Thus the attachment vector is
\[
(k_1,k_2,k_3,k_4,k_5,k_6)=(3,2,0,0,0,3).
\]
The resulting canonical caterpillar is shown in Figure~\ref{fig:canonical-example}.

\medskip

The condition $K\ge c$ is necessary to attain maximum degree $\Delta$, whereas $K\le c(D-1)$ expresses the total capacity of the internal vertices. 
Together, these inequalities are equivalent to $D\in\cD_{n,\Delta}$. Thus the construction has enough capacity and attains degree $\Delta$. In particular, $C_{n,\Delta,D}$ has order $n$, maximum degree $\Delta$, and diameter $D$.

We establish optimality in two steps. First, strict convexity forces the additional leaves to be concentrated, all but at most one internal vertex receive either no additional leaves or the full number $c$. We then determine where these attachment counts must be placed.

\begin{lemma}
\label{lem:concentration}
Let $a<0$ and $b>0$. Among vectors satisfying
\eqref{eq:allocation-constraints}, every maximizer of
\eqref{eq:caterpillar-value} has at most one entry strictly between $0$ and $c$.
\end{lemma}
\begin{proof}
For fixed $e_i$, the function
\[
f_i(t)=(t+2)^a e_i^b+t(e_i+1)^b
\]
is strictly convex, because
$f_i''(t)=a(a-1)(t+2)^{a-2}e_i^b>0$.
Suppose that $0<k_i,k_j<c$ for distinct $i,j$, and put $m=k_i+k_j$.
Keeping their sum fixed amounts to maximizing
\[
f_i(t)+f_j(m-t)
\quad\text{on}\quad
[\,\max\{0,m-c\},\min\{c,m\}\,].
\]
This function is strictly convex, and the initial value $t=k_i$ is an
interior point. Both endpoints are integers, so one endpoint gives a
strictly larger value at an admissible integer pair. Since some entry
already equals $c$, and neither $k_i$ nor $k_j$ does, that entry is
unchanged. The exact maximum degree is therefore preserved, contradicting maximality. For $c=1$, the assertion is immediate, since every admissible entry is either zero or one.
\end{proof}

The concentration lemma restricts the possible attachment counts but does not determine their positions along the path. The next lemma shows that larger counts must be assigned to vertices of greater eccentricity.

\begin{lemma}
\label{lem:rearrangement}
Let $a<0$ and $b\ge1$. If $e_i>e_j$ and $k_i<k_j$, exchanging $k_i$ and $k_j$ strictly increases \eqref{eq:caterpillar-value}.
\end{lemma}
\begin{proof}
Write $p=k_j>q=k_i$ and
$\eta=(q+2)^a-(p+2)^a$. Since $a<0$ and $p,q$ are nonnegative integers, $0<\eta<1$. The difference between the contribution of $p$ attachments and that of $q$ attachments at eccentricity $e$ is
\[
G_{p,q}(e)=(p-q)(e+1)^b-\eta e^b.
\]
Since $p-q\ge1$, $0<\eta<1$, and $b\ge1$, we have,
for $e>0$,
\[
G'_{p,q}(e)=b\big((p-q)(e+1)^{b-1}-\eta e^{b-1}\big)>0.
\]
The exchange preserves all constraints in \eqref{eq:allocation-constraints}
and increases the total by $G_{p,q}(e_i)-G_{p,q}(e_j)>0$.
\end{proof}

Combining concentration with the exchange argument determines the maximizing allocation. The only remaining choices concern positions of equal eccentricity. We show that these choices yield isomorphic trees.

\begin{proposition}
\label{prop:fixed-diameter}
Let $a<0$, $b\ge1$, $\Delta\ge3$, and $D\in\cD_{n,\Delta}$.
Among caterpillars of order $n$, maximum degree $\Delta$, and diameter $D$, the unique maximizer of $\DEI_{a,b}$, up to isomorphism, is $C_{n,\Delta,D}$.
\end{proposition}
\begin{proof}
Write $K=qc+r$, where $0\le r<c$. By
Lemma~\ref{lem:concentration}, any maximizer has $q$ entries equal to $c$, one entry equal to $r$ if $r>0$, and all other entries zero.
By Lemma~\ref{lem:rearrangement}, no smaller count can occupy a
position of strictly greater eccentricity than a larger count. Thus the
allocation agrees with Definition~\ref{def:canonical}, except possibly
for the order of counts at positions of equal eccentricity.

For uniqueness, positions of equal eccentricity form
reflected pairs, except for a possible single middle
position. After ordering positions by nonincreasing eccentricity and breaking ties by nonincreasing attachment count, the counts consist of $q$ copies of $c$, followed by $r$ if $r>0$, and then zeros. 
Thus, at most one reflected pair has unequal counts. All other pairs
have equal counts on both sides, so interchanging the unequal pair is realized by reflecting the entire path. The resulting trees are therefore isomorphic.
This argument also covers $r=0$.
\end{proof}

\begin{remark}
Proposition~\ref{prop:fixed-diameter} concerns caterpillars. It is not a claim about all trees of fixed diameter, the transformation in
Lemma~\ref{lem:maximizer-caterpillar} can change the diameter.
\end{remark}

\subsection{The global maximum}

We now remove the fixed-diameter restriction. Every global maximizer is a caterpillar, and the preceding proposition identifies the unique optimal caterpillar for each feasible diameter. Therefore, it remains only to compare the canonical caterpillars
$C_{n,\Delta,D}$ as $D$ varies over $\cD_{n,\Delta}$.

\begin{theorem}
\label{thm:global-maximum}
Let $n\ge4$, $3\le\Delta\le n-1$, $a<0$, and $b\ge1$. Then
\begin{equation}
\label{eq:global-maximum}
\max_{T\in\cT_{n,\Delta}}\DEI_{a,b}(T)
=\max_{D\in\cD_{n,\Delta}}\DEI_{a,b}(C_{n,\Delta,D}).
\end{equation}
Moreover, a tree $T\in\cT_{n,\Delta}$ is a maximizer if and only if it is isomorphic to $C_{n,\Delta,D}$ for some $D$ attaining the maximum on the right.
For $\Delta=2$, the unique tree in the class is $P_n$.
\end{theorem}

\begin{proof}
A maximizer exists because the class is finite up to isomorphism. By Lemma~\ref{lem:maximizer-caterpillar}, it is a caterpillar. Its diameter satisfies \eqref{eq:diameter-set}, because its attachment counts satisfy \eqref{eq:allocation-constraints}. 
By Proposition~\ref{prop:fixed-diameter}, it is isomorphic to $C_{n,\Delta,D}$ for its diameter $D$. Conversely, each candidate belongs to $\cT_{n,\Delta}$. These observations prove the maximum identity and the complete equality characterization.
\end{proof}

For direct evaluation, start from the index of the path and add the
changes caused by the attached leaves. List the internal eccentricities in nonincreasing order as
\[
e_t^*=D-\left\lceil\frac t2\right\rceil,
\qquad 1\le t\le D-1.
\]
Writing $K=qc+r$ as above, define
\[
\Phi_{a,b}(e,k)=\big((k+2)^a-2^a\big)e^b+k(e+1)^b.
\]
Here $\Phi_{a,b}(e,k)$ is the change in the index caused by attaching $k$ leaves to an internal path vertex with eccentricity $e$, its degree increases from $2$ to $k+2$, and each new leaf contributes $(e+1)^b$.
Then
\begin{equation}
\label{eq:general-candidate}
\DEI_{a,b}(C_{n,\Delta,D})
=2D^b+2^a\sum_{t=1}^{D-1}(e_t^*)^b
 +\sum_{t=1}^{q}\Phi_{a,b}(e_t^*,c)
+\Phi_{a,b}(e_{q+1}^*,r).
\end{equation}
The last term is omitted when $r=0$. In particular, no undefined
$e_{q+1}^*$ is used when all internal positions are filled.


\section{The inverse connective eccentricity index}
\label{sec:inverse-index}

We now specialize the preceding results to the inverse connective eccentricity index,
\[
\ICE(G)=\DEI_{-1,1}(G)
=\sum_{v\in V(G)}\frac{\ecc_G(v)}{d_G(v)}.
\]
We first derive an explicit formula for the canonical caterpillars. We then show that the broom uniquely maximizes this index among trees of the largest possible diameter. Finally, we construct trees of smaller diameter whose index exceeds that of the broom, showing that the optimal diameter need not be the largest feasible one.

\subsection{An explicit value for every candidate}

The candidate-value formula is obtained by starting with a path and accounting for the additional leaves. We therefore begin with the value of the index on $P_{D+1}$.

In $\ICE(P_{D+1})$, the sum of the internal eccentricities is $3h^2-2h$ when $D=2h$, and $3h^2+h$ when $D=2h+1$. Each internal vertex has degree two, so this sum contributes half its value to the index. The two endpoints contribute $2D$.

For a nonnegative integer $m$, let $\eps_m=0$ if $m$ is even and $\eps_m=1$ if $m$ is odd. For $D\ge1$, summing the internal eccentricities of a path thus gives
\begin{equation}
\label{eq:path-value}
\ICE(P_{D+1})=\frac{3D^2}{8}+\frac{3D}{2}+\frac{\eps_D}{8}.
\end{equation}

For the inverse index, the contribution of an attached group of leaves is affine in the eccentricity of its attachment vertex. This allows the general candidate formula to be expressed using only $n$, $\Delta$, $D$, and the quotient and remainder of $K$ upon division by $c$.

\begin{proposition}
\label{prop:explicit-ice}
Let $n\ge4$, $3\le\Delta\le n-1$, and $D\in\cD_{n,\Delta}$. Put $c=\Delta-2$ and write $K=n-D-1=qc+r$, where $0\le r<c$. Define
\[
A(k)=k+\frac1{k+2}-\frac12,
\qquad k\in\{0,1,2,\ldots\}.
\]
Then
\begin{equation}
\label{eq:explicit-ice}
\ICE(C_{n,\Delta,D})
=\ICE(P_{D+1})+K
 +A(c)\left(qD-\left\lfloor\frac{(q+1)^2}{4}\right\rfloor\right)
+A(r)\left(D-\left\lceil\frac{q+1}{2}\right\rceil\right),
\end{equation}
where the last term is omitted if $r=0$.
\end{proposition}

\begin{proof}
We obtain $C_{n,\Delta,D}$ from the path $P_{D+1}$ by attaching leaves according to the canonical allocation. The original path remains diametral, so Lemma~\ref{lem:endpoints} implies that the eccentricities
of its vertices are unchanged. In particular, an internal path vertex $u_i$ still has eccentricity $e_i=\max\{i,D-i\}$, and every new leaf attached to it has eccentricity $e_i+1$.

Consider an internal path vertex of eccentricity $e$ to which $k$ additional leaves are attached. Its degree increases from $2$ to $k+2$, changing its contribution to the index from $e/2$ to $e/(k+2)$.
Each of the $k$ new leaves has degree one and contributes $e+1$. Thus the total increment associated with this attachment group is
\[
\frac{e}{k+2}-\frac{e}{2}+k(e+1)
=
\left(k+\frac{1}{k+2}-\frac12\right)e+k
=A(k)e+k.
\]
The two endpoints retain their degrees and eccentricities, so their contributions require no adjustment.

Recall that $K=qc+r$, where $0\le r<c$.
In the canonical allocation, the first $q$ positions in the prescribed order each receive $c$ leaves. Their eccentricities are
\[
e_t^*=D-\left\lceil\frac t2\right\rceil,
\qquad 1\le t\le q.
\]
Consequently, these full groups contribute a total increment of
\[
A(c)\sum_{t=1}^{q}e_t^*+qc.
\]
To evaluate the sum, we use
\[
\sum_{t=1}^{q}e_t^*
=qD-\sum_{t=1}^{q}\left\lceil\frac t2\right\rceil
=qD-\left\lfloor\frac{(q+1)^2}{4}\right\rfloor.
\]
The last equality follows by summing the sequence $1,1,2,2,\ldots$ through its first $q$ terms.

If $r>0$, the remaining $r$ leaves are attached at the next position, whose eccentricity is
\[
e_{q+1}^*=D-\left\lceil\frac{q+1}{2}\right\rceil.
\]
This final group contributes $A(r)e_{q+1}^*+r$.
Adding all increments to $\ICE(P_{D+1})$ and using $qc+r=K$ gives \eqref{eq:explicit-ice}.
If $r=0$, there is no final group, and the corresponding term is omitted.
\end{proof}

\subsection{The maximum among trees of largest diameter}

The largest possible diameter in $\cT_{n,\Delta}$ is $n-\Delta+1$. At this diameter, the canonical caterpillar is the broom. The structural characterization from Lemma~\ref{lem:max-diameter-structure} therefore allows us to identify the maximum over all trees attaining this diameter.

\begin{corollary}
\label{prop:broom-max-diameter}
Let $T\in\cT_{n,\Delta}$ and $\diam(T)=n-\Delta+1$. Then
\[
\ICE(T)\le\ICE(B_{n,\Delta}),
\]
with equality if and only if $T\cong B_{n,\Delta}$.
\end{corollary}

\begin{proof}
For $\Delta=2$ there is only the path. For $\Delta\ge3$,
Lemma~\ref{lem:max-diameter-structure} implies that $T$ is a caterpillar.
For $D=n-\Delta+1$, we have $K=c$, and the canonical caterpillar attaches all $c$ leaves at $u_1$. This tree is $B_{n,\Delta}$.
The conclusion follows from Proposition~\ref{prop:fixed-diameter}.
\end{proof}

The value for the broom can also be expressed directly in terms of $L=n-\Delta$:
\begin{equation}
\label{eq:broom-ice}
\ICE(B_{n,\Delta})=\frac L\Delta
 +\frac12\sum_{i=1}^{L-1}\max\{L-i,i+1\}+\Delta(L+1).
\end{equation}
The sum is $3h^2-h$ when $L=2h$, and $3h^2+2h$ when $L=2h+1$.

\subsection{The broom need not be a global maximizer}

The preceding corollary determines the optimum only among trees of largest diameter. To examine global optimality, we compare the broom with a canonical caterpillar whose diameter is one smaller. This comparison already produces an infinite family of counterexamples to global optimality of the broom.

\begin{figure}[htbp]
\centering
\begin{tikzpicture}[
    x=1.3cm,
    y=1cm,
    vertex/.style={
        circle,
        draw,
        fill=black,
        inner sep=0pt,
        minimum size=5pt
    },
    every label/.style={font=\small}
]
\foreach \x/\lab in {
    0/0,
    1/1,
    2/2,
    3/3,
    5/{n-6},
    6/{n-5},
    7/{n-4},
    8/{n-3}
}{
    \node[vertex, label=below:{$x_{\lab}$}]
        (v\x) at (\x,0) {};
}

\foreach \i/\j in {0/1,1/2,2/3,5/6,6/7,7/8}{
    \draw (v\i)--(v\j);
}

\draw[loosely dotted] (v3)--(v5);

\draw (v1)--++(0,1.2) node[vertex] {};
\draw (v7)--++(0,1.2) node[vertex] {};

\end{tikzpicture}
\caption{The canonical caterpillar
$H_n=C_{n,3,n-3}$, shown schematically for $n\ge10$.
The dotted segment represents the portion of the diametral path between $x_3$ and $x_{n-6}$.
The two additional leaves are attached at $x_1$ and $x_{n-4}$.}
\label{fig:double-ended}
\end{figure}
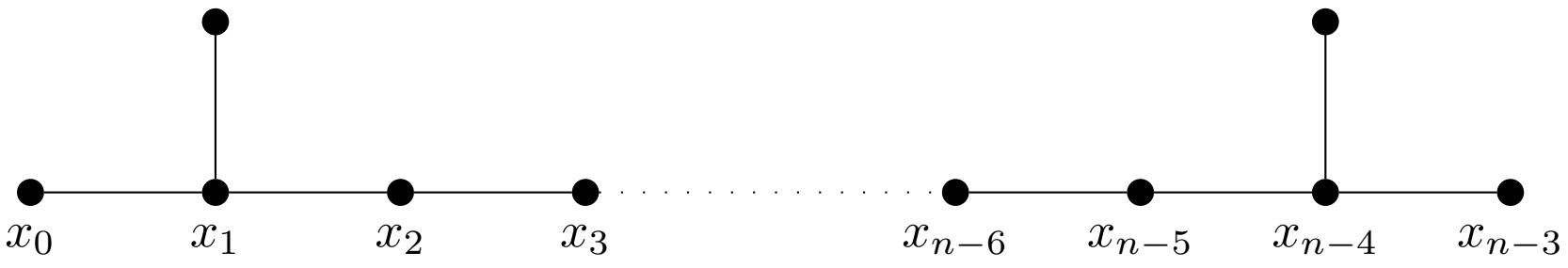

\begin{proposition}
\label{prop:broom-counterexample}
For $n\ge6$, let $H_n$ be obtained from the path
$x_0x_1\cdots x_{n-3}$ by adding one leaf at $x_1$
and one leaf at $x_{n-4}$; see
Figure~\ref{fig:double-ended} for a schematic
illustration. Then $H_n\in\cT_{n,3}$ and
\begin{equation}
\label{eq:broom-difference}
\ICE(H_n)-\ICE(B_{n,3})=
\begin{cases}
(n-32)/12,&n\text{ even},\\
(n-35)/12,&n\text{ odd}.
\end{cases}
\end{equation}
Thus $\ICE(H_{32})=\ICE(B_{32,3})=1223/3$, while
$\ICE(H_{34})=459>2753/6=\ICE(B_{34,3})$.
\end{proposition}

\begin{proof}
The construction gives order $n$, maximum degree $3$, and diameter
$n-3$. It is the canonical tree $C_{n,3,n-3}$, with two occupied
attachment positions. Since $A(1)=5/6$, Proposition~\ref{prop:explicit-ice} gives
\[
\ICE(H_n)=\ICE(P_{n-2})+2+\frac53(n-4).
\]
For the broom, with diameter $n-2$ and one attachment position, it gives
\[
\ICE(B_{n,3})=\ICE(P_{n-1})+1+\frac56(n-3).
\]
Subtracting and applying \eqref{eq:path-value} yields
\[
\ICE(H_n)-\ICE(B_{n,3})
=\frac n{12}-\frac{67}{24}
 +\frac{\eps_{n-3}-\eps_{n-2}}8,
\]
which is \eqref{eq:broom-difference}. The specific values follow by substitution. The trees in each comparison are nonisomorphic because their diameters differ.
\end{proof}

Consequently, $B_{n,3}$ is not a global maximizer for any even $n\ge34$ or any odd $n\ge37$.
Thus maximizing the diameter does not, in general, maximize the inverse connective eccentricity index.

\section{The maximum for trees of maximum degree three}
\label{sec:degree-three}

Finally, we complete the maximization of the inverse connective eccentricity index for trees of maximum degree exactly three by determining all maximizing diameters.
For maximum degree exactly three, each internal path vertex can carry
at most one additional leaf. The quotient and remainder in
\eqref{eq:explicit-ice} therefore simplify, and the candidate value
becomes quadratic once the parity of the diameter is fixed. This allows
us to determine every maximizing diameter analytically.

The feasible set of caterpillar diameters is
$\cD_{n,3}=\cI_n$, where
\[
\cI_n=\{D\in\mathbb Z:\lceil n/2\rceil\le D\le n-2\},\qquad n\ge4.
\]
\begin{theorem}
\label{thm:subcubic}
For $n\ge4$, put
\begin{align}
\label{eq:subcubic-quadratic}
F_n(D)={}&-\frac23D^2+\left(\frac{5n}{4}-\frac13\right)D
 -\frac{5n^2}{24}+n-1
 +\frac{\eps_D}{8}+\frac{5\eps_{n-D}}{24}.
\end{align}
Then
\[
\max_{T\in\cT_{n,3}}\ICE(T)=\max_{D\in\cI_n}F_n(D),
\]
and, up to isomorphism, all maximizing trees are the canonical
caterpillars $C_{n,3,D}$ corresponding to maximizing diameters.

More explicitly, let $d_n=(15n-4)/16$ and
\[
S_0=\argmin_{\substack{D\in\cI_n\\D\equiv 0\pmod2}}|D-d_n|,\quad
S_1=\argmin_{\substack{D\in\cI_n\\D\equiv 1\pmod2}}|D-d_n|.
\]
For $p\in\{0,1\}$, set $S_p=\emptyset$  if  $\cI_n$ contains no integer congruent to $p$ modulo $2$.
Then
\[
\max_{T\in\cT_{n,3}}\ICE(T)=\max_{D\in S_0\cup S_1}F_n(D),
\qquad |S_0\cup S_1|\le4.
\]
Every maximizing diameter belongs to $S_0\cup S_1$.
\end{theorem}
\begin{proof}
Set $c=1$, $q=K=n-D-1$, and $r=0$ in
\eqref{eq:explicit-ice}. This gives
\[
F_n(D)=\ICE(P_{D+1})+n-D-1
 +\frac56\left((n-D-1)D-\left\lfloor\frac{(n-D)^2}{4}\right\rfloor\right).
\]
Using $\lfloor m^2/4\rfloor=(m^2-\eps_m)/4$ and \eqref{eq:path-value} yields \eqref{eq:subcubic-quadratic}.
The global characterization follows from Theorem~\ref{thm:global-maximum}.

For fixed parity of $D$, both parity terms are constant. Completing the
square gives
\begin{equation}
\label{eq:subcubic-square}
F_n(D)=-\frac23(D-d_n)^2
 +\frac{145n^2}{384}+\frac{11n}{16}-\frac{23}{24}
 +\frac{\eps_D}{8}+\frac{5\eps_{n-D}}{24}.
\end{equation}
It is therefore enough to retain the closest feasible integer or integers to $d_n$ within each parity class. Each such set has at most two elements.
The definition includes endpoints when $d_n$ lies outside the feasible
interval and retains every tie.
\end{proof}

\begin{corollary}
\label{cor:subcubic-asymptotic}
As $n\to\infty$, every maximizer of $\ICE$ in $\cT_{n,3}$ has diameter
\[
D=\frac{15}{16}n+\mathcal{O}(1)
\]
and $n/16+\mathcal{O}(1)$ leaves. Moreover,
\[
\max_{T\in\cT_{n,3}}\ICE(T)
=\frac{145}{384}n^2+\frac{11}{16}n+\mathcal{O}(1).
\]
\end{corollary}
\begin{proof}
For sufficiently large $n$, $d_n$ lies in the interior of the feasible
interval, with its distance to both endpoints tending to infinity. Each
nonempty parity class has a closest feasible value within distance one
of $d_n$. By Theorem~\ref{thm:subcubic}, all maximizing diameters have this
bounded distance. Apply \eqref{eq:subcubic-square}. Finally, the canonical
caterpillar of maximum degree three has $K+2=n-D+1$ leaves.
\end{proof}

\begin{remark}
The preceding results also give a direct way to determine the maximum without enumerating trees. For fixed $n$ and $\Delta\ge3$, one compares the explicit values of the canonical caterpillars over the feasible diameters.
When $\Delta=3$, the comparison reduces to at most four diameters.
\end{remark}

\section{Conclusions and further directions}
\label{sec:conclusions}

We have reduced the maximization of $\DEI_{a,b}$ over trees of prescribed order and exact maximum degree to a comparison of canonical caterpillars when $a<0$ and $b\ge1$. The argument separates two structural questions,
a transfer preserving the degree multiset excludes non-caterpillars, and convexity together with an exchange argument determines the leaf allocation at each fixed diameter. The resulting characterization includes all maximizers, including ties between different diameters.

For the inverse connective eccentricity index, the canonical values have an explicit rational formula. The broom remains the unique maximizer among trees of largest possible diameter, but it does not always attain the global maximum. For maximum degree three, optimization over the diameter is complete: the relevant values form a concave quadratic on each parity class, and all maximizing diameters lie among at most four candidates. In particular, the optimal diameter is $15n/16+\mathcal{O}(1)$, and the maximum index is $145n^2/384+11n/16+\mathcal{O}(1)$.

Several questions remain. For $\Delta\ge4$, an explicit classification of the maximizing diameters for $\ICE$ would strengthen the finite characterization obtained here. For general $a<0$, $b\ge1$, it is also natural to determine how the optimal diameter and possible ties depend on the parameters. The range $0<b<1$ requires further analysis, since the increment inequality used in the caterpillar reduction reverses there; this observation alone does not determine the form of its maximizers. Finally, the minimum problem in $\cT_{n,\Delta}$ remains outside the scope of the present results. These directions would extend and refine our contribution to Problem~3.1 in \cite{CasselgrenMasre2024}.


\bibliographystyle{fundam}
\bibliography{citations}

\end{document}